\documentclass[11pt]{amsart}
\usepackage[margin=1.2in,marginparsep=0.1in,marginparwidth=1in]{geometry}
\usepackage{amssymb,amsmath,amsthm,amstext,amscd,latexsym,graphics,graphicx,bbm,caption}
\usepackage[usenames,dvipsnames,svgnames,table]{xcolor}
\usepackage[plainpages=false,colorlinks=true, pagebackref]{hyperref}
\usepackage{tikz}
\usetikzlibrary{positioning}
\usepackage[nameinlink,capitalize]{cleveref}
\usetikzlibrary{cd}
\usepackage{booktabs}
\usepackage{tcolorbox}
\tcbuselibrary{breakable,skins}

\hypersetup{
  colorlinks=true,
  linkcolor=blue!55!black,
  citecolor=green!40!black,
  urlcolor=blue!60!black
}

\tikzset{>=stealth}
\hypersetup{citecolor=Sepia,linkcolor=blue, urlcolor=blue}

\usepackage{cite}   

\makeatletter
\def\@tocline#1#2#3#4#5#6#7{\relax
  \ifnum #1>\c@tocdepth 
  \else
    \par \addpenalty\@secpenalty\addvspace{#2}%
    \begingroup \hyphenpenalty\@M
    \@ifempty{#4}{%
      \@tempdima\csname r@tocindent\number#1\endcsname\relax
    }{%
      \@tempdima#4\relax
    }%
    \parindent\z@ \leftskip#3\relax \advance\leftskip\@tempdima\relax
    \rightskip\@pnumwidth plus4em \parfillskip-\@pnumwidth
    #5\leavevmode\hskip-\@tempdima
      \ifcase #1
       \or\or \hskip 2em \or \hskip 2em \else \hskip 3em \fi%
      #6\nobreak\relax
    \dotfill\hbox to\@pnumwidth{\@tocpagenum{#7}}\par
    \nobreak
    \endgroup
  \fi}
\makeatother
\newtheorem{intro-thm}{Theorem}[]
\theoremstyle{plain}
\newtheorem{thm}{Theorem}[section]
\newtheorem{theorem}[thm]{Theorem}

\newtheorem{lemma}[thm]{Lemma}
\newtheorem{corollary}[thm]{Corollary}
\newtheorem{proposition}[thm]{Proposition}

\theoremstyle{definition}

\newtheorem{definition}[thm]{Definition}
\newtheorem{example}[thm]{Example}

\newcommand{\inj}{\hookrightarrow}

\newcommand{\inv}{\mathrm{inv}}
\newcommand{\Ram}{{\mathrm{Ram}}}
\newcommand{\Br}{{\mathrm{Br}}}

\newcommand{\per}{{\rm per}}
\newcommand{\ind}{{\rm ind}}

\newcommand{\Aut}{{\rm Aut}}

\newcommand{\Gal}{{\rm Gal}}

\newcommand{\sL}{{\mathcal L}}

\newcommand{\F}{{\mathbb F}}

\newcommand{\Q}{{\mathbb Q}}

\newcommand{\Z}{{\mathbb Z}}

\newcommand{\ab}[1]{\langle {#1} \rangle}

\input{xy}
\xyoption{all}
\hypersetup{
  colorlinks=true,
  linkcolor=blue!55!black,
  citecolor=green!40!black,
  urlcolor=blue!60!black
}

\newtcolorbox{keybox}{
  breakable,
  enhanced,
  colback=gray!4,
  colframe=gray!55,
  boxrule=0.7pt,
  arc=2mm,
  left=5mm,right=5mm,top=2mm,bottom=2mm
}

\newtcolorbox{warningbox}{
  breakable,
  enhanced,
  colback=orange!5,
  colframe=orange!60!black,
  boxrule=0.7pt,
  arc=2mm,
  left=5mm,right=5mm,top=2mm,bottom=2mm
}
\begin{document}

\title[Automorphism group of Severi--Brauer varieties of prime degree]{On prime-order subgroups of automorphism groups of Severi--Brauer varieties}
\author[Biswanath Samanta]{Biswanath Samanta}

\address{Department of Mathematical Sciences, Indian Institute of Science Education and Research Mohali, SAS Nagar, Punjab - 140306, India } \email{biswa.uoh@gmail.com}
	
\subjclass[2020]{Primary 14J50, 16K20; Secondary 14G05, 11R18}
\thanks{\textit{Keywords and phrases.} Severi--Brauer varieties, automorphism groups, central division algebras, cyclotomic extensions, rational points.}

\begin{abstract}
Let $p$ be an odd prime and $k$ be a global field of characteristic different from $p$. For a non-trivial Severi--Brauer variety $V$ of degree $p$ over $k$, we give a necessary and sufficient condition for every non-trivial finite subgroup of $\operatorname{Aut}(V)$ to be isomorphic to $\mathbb{Z}/p\mathbb{Z}$. We express this condition in terms of the existence of rational points on $V$ over certain cyclotomic extensions of $k$. As a consequence, we show that this holds for all such $V$ whenever $\zeta_p \notin k$ and $k$ has no cyclic degree $p$ cyclotomic extension. In particular, it holds for number fields linearly disjoint from $\mathbb{Q}^{\mathrm{ab}}$, recovering some recent results over $\mathbb{Q}$.
\end{abstract}

\maketitle
\section{Introduction}

There is a well-known one-to-one correspondence between central simple algebras of degree $n$ over a field $k$ and Severi--Brauer varieties of degree $n$ (equivalently, of dimension $n-1$) over $k$. Moreover, this correspondence preserves automorphism groups. More precisely, if $V$ is the Severi--Brauer variety corresponding to a central simple algebra $A$ over a field $k$, then
$
\Aut(V)\cong \Aut(A)\cong A^*/k^*,
$
where the second isomorphism follows from the Skolem--Noether
theorem. In particular, we can study finite subgroups of $\Aut(V)$ by studying finite subgroups of $A^*/k^*$.

A natural question is to determine which finite groups can act regularly and faithfully on a Severi--Brauer variety. In this generality this question has not much meaningful answer. By Wedderburn's theorem, every central simple algebra over $k$ is isomorphic to $M_n(D)$ for some integer $n \ge 1$ and some central division algebra $D$ over $k$. Also every finite group embeds into the automorphism group of a sufficiently large matrix algebra over $D$. It is therefore natural to restrict attention to minimal Severi--Brauer varieties. We call a Severi--Brauer variety minimal if the corresponding central simple algebra is a division algebra. Geometrically, a Severi--Brauer variety is minimal if and only if it contains no non-trivial twisted linear Severi--Brauer subvarieties. By Wedderburn's theorem, every non-trivial Severi--Brauer variety of prime degree $p$ is automatically minimal. Therefore, it is natural to focus on prime degree Severi--Brauer variety for this problem. In this generality, the question of classifying finite subgroups of $\Aut(V)$ was proposed by Anna Savelyeva, who gave restrictions on the possible finite subgroups of $\Aut(V)$ \cite[Theorem~1.4]{Sav}.

In this paper, we study finite subgroups of the automorphism group of a non-trivial Severi--Brauer variety of odd prime degree over a global field. Our work is motivated by \cite{SV} and, in part, by Shramov's problem of relating finite group actions on Severi--Brauer varieties to the arithmetic of the base field \cite{Shr}. More specifically, we address the following question.

\medskip
\noindent\textbf{Question.}
For a fixed odd prime $p$, can we classify the pairs $(k,V)$, where $k$ is a global field of characteristic different from $p$ and $V$ is a non-trivial Severi--Brauer variety of degree $p$ over $k$, such that every non-trivial finite subgroup of $\Aut(V)$ is isomorphic to $\mathbb Z/p\mathbb Z$?
\medskip


Our goal in this paper is to answer this question by giving a classification in terms of the existence of rational points on $V$ over certain cyclotomic extensions of the ground field. The relevance of cyclotomic extensions comes from the fact that elements of finite order in $\Aut(V)$ can be studied
through roots of unity in suitable extensions of $k$. To formulate our criterion, we first introduce a finite set of cyclic degree $p$ cyclotomic extensions of $k$, without redundant contributions from roots of unity already contained in $k$. More precisely, for an odd prime $p$ and a global field $k$ of characteristic different from $p$, we define

\begin{equation}\label{definition of L_{k,p}}
\sL_{k,p}:=
\left\{
k(\zeta_m)/k:
[k(\zeta_m):k]=p
\text{ and }
\zeta_q\notin k
\text{ for every prime }q\mid m
\right\}.
\end{equation}
By Lemma~\ref{Cyclic degree $p$ cyclotomic extension}, the set $\sL_{k,p}$ is finite. We will see in Proposition~\ref{subgroup of Aut} how these extensions
arise naturally in the study of finite subgroups of $\Aut(V)$.

Our main result gives the desired classification in terms of this set of extensions.


\begin{theorem}\label{main theorem}
Let $V$ be a non-trivial Severi--Brauer variety of odd prime degree $p$ over a global field $k$ of characteristic different from $p$. Then every non-trivial finite subgroup of $\Aut(V)$ is isomorphic to $\Z/p\Z$ if and only if $\zeta_p \not\in k$ and $V(L)=\emptyset$ for every $L \in \sL_{k,p}$.
\end{theorem}

By the local-global principle for Severi--Brauer varieties (see, for example, Definition~\ref{exact seq of global CFT}), the condition $V(L)=\emptyset$ for every $L\in\sL_{k,p}$ can be expressed in terms of local conditions. More precisely, it is equivalent to saying that for every $L\in\sL_{k,p}$, there exists a place $v\in\Ram(V)$ that splits in $L/k$ (see proof of Proposition~\ref{subgroup of Aut}). Thus, by Lemma~\ref{Cyclic degree $p$ cyclotomic extension} and Eq.\eqref{definition of ram D}, this property of $\Aut(V)$ is controlled by finitely many arithmetic conditions on the ramification places of $V$. In particular, the criterion can be checked using the local arithmetic data of the corresponding central division algebra.

Example~\ref{may not be uniform} shows that the conclusion of Theorem~\ref{main theorem} does not hold uniformly for all Severi--Brauer varieties over a given ground field. Nevertheless, we obtain the following uniform result, which applies to every non-trivial Severi--Brauer variety of degree $p$ over certain global fields.

\begin{corollary}\label{main corollary}
Let $p$ be an odd prime and $k$ be a global field of characteristic different from $p$. Suppose that $\zeta_p\notin k$ and that $k$ has no cyclic degree-$p$
cyclotomic extension. Then, for every non-trivial Severi--Brauer variety $V$ of degree $p$ over $k$, every non-trivial finite subgroup of $\Aut(V)$ is isomorphic to $\Z/p\Z$.

In particular, the conclusion holds if $k$ is a number
field linearly disjoint from $\Q^{\mathrm{ab}}$ over $\Q$.
\end{corollary}
\subsection{Relation to earlier work}

The study of finite subgroups of automorphism groups of Severi--Brauer varieties has received considerable attention in recent years. Over fields of characteristic zero, Shramov \cite{Shr} classified all finite groups that can act by automorphisms (and birational automorphisms) on non-trivial Severi--Brauer surfaces. Over $\Q$, this classification restricts every finite subgroup of $\Aut(V)$ to a subgroup of $(\Z/3\Z)^2$. Subsequently, Vikulova \cite{Vik} improved this result by proving that any non-trivial finite subgroup of $\Aut(V)$ is isomorphic to $\Z/3\Z$ for any non-trivial Severi--Brauer surface $V$ over $\Q$.

For higher-dimensional Severi--Brauer varieties $V$ of prime degree $p$, Savelyeva \cite{Sav} gives a restriction on the possible finite subgroups of $\Aut(V)$. Sonina \cite{Son} extended this to arbitrary fields and constructed examples realizing various finite groups as subgroups of $\Aut(V)$. Most recently, Serova and Vikulova \cite{SV} generalized Vikulova's theorem to arbitrary odd prime degree. They showed that every non-trivial finite subgroup of $\Aut(V)$ for a non-trivial Severi--Brauer variety $V$ of odd prime degree $p$ over $\Q$ is isomorphic to $\Z/p\Z$.

In this paper, we addresses a complementary arithmetic question, motivated in part by Shramov's problem of relating finite group actions on Severi--Brauer varieties to the arithmetic of the base field and the associated central simple algebra \cite{Shr}. The main result provides an exact arithmetic characterization over global fields $k$ of the pairs
$(k,V)$ for which every non-trivial finite subgroup of $\Aut(V)$ is isomorphic to $\Z/p\Z$. This characterization is expressed in terms of the existence of rational points on $V$ over certain cyclotomic extensions of $k$. Thus, it directly links the group-theoretic structure of $\Aut(V)$ to the arithmetic of $V$. In particular, specializing this characterization to $k = \mathbb{Q}$ recovers the automorphism-group theorems of Vikulova \cite{Vik} (for $p = 3$) and Serova--Vikulova \cite{SV} (for all odd primes $p$).

\subsection{Strategy of the proof}
The proof of Theorem~\ref{main theorem} combines the structure theory of finite subgroups of automorphism groups of Severi--Brauer varieties with the arithmetic of global fields.

The proof is divided into two parts. In Section~\ref{arbitrary field}, we study the structure of finite subgroups of the automorphism group of a Severi--Brauer variety of odd prime degree over an arbitrary field. We begin by studying cyclic subgroups of $\Aut(V)$ and their relation to rational points on $V$ over finite extensions of the base field. In particular, we establish a criterion for the existence of a cyclic subgroup of order coprime to $p$ in $\Aut(V)$ in terms of rational points over suitable cyclotomic extensions of degree $p$. We then use the structure of finite subgroups of $\Aut(V)$ to reduce the problem to understanding cyclic subgroups of order prime to $p$ and the possible $p$-subgroups.

In Section~\ref{Severi--Brauer varieties over global fields}, we consider the case where the ground field $k$ is global. Using the arithmetic properties of global fields, we relate the existence of cyclic subgroups of $\Aut(V)$ to the splitting of the corresponding central division algebra $D$ over suitable cyclotomic extensions of $k$. We collect these extensions into a set denoted by $\sL_{k,p}$ (see Eq.~\eqref{definition of L_{k,p}} for the precise definition). We then show that this set is finite whenever $k$ is a global field. This allows us to express the existence of certain finite subgroups in terms of finitely many local arithmetic conditions on the ramification places of $D$. In particular, these conditions can be checked using the local arithmetic data of $D$. Finally, we show that the absence of rational points over all extensions in $\sL_{k,p}$, together with the condition $\zeta_p\notin k$, is precisely what rules out finite subgroups other than $\Z/p\Z$.
\subsection{Notation and conventions.}
Throughout this paper, $p$ denotes an odd prime and $k$ denotes a global field of characteristic different from $p$, unless otherwise stated. We write $\zeta_m$ for a primitive $m$-th root of unity in a fixed separable closure of $k$. For a global field $k$, let $\Omega_k$ denote the set of places of $K$, and let $k_v$ be the completion of $k$ at $v\in\Omega_k$. We write
$
\inv_v:\Br(k_v)\to \Q/\Z
$
for the local invariant map.

We recall the fundamental exact sequence from global class field theory
\begin{equation}\label{exact seq of global CFT}
0\longrightarrow \Br(k)
\longrightarrow \bigoplus_{v\in\Omega_k}\Br(k_v)
\xrightarrow{\ \sum_v\inv_v\ }
\Q/\Z
\longrightarrow 0.
\end{equation}
The injectivity of the first map is also known as the local-global principle for central simple algebras. We use $\Aut(V)$ to denote the group of automorphisms of $V$ over $k$. For a field extension $L/k$, we write $V(L)$ for the set of $L$-rational points of $V$. We denote by $A^*$ the multiplicative group of units of a central simple algebra $A$.

Let $V$ be a minimal Severi--Brauer variety of degree $p$
over $k$, and let $D$ be the corresponding division algebra of
degree $p$. We denote the ramification set of $D$ by
\begin{equation}\label{definition of ram D}
\Ram(D):=\{v\in\Omega_k:\inv_v(D)\neq 0\}.
\end{equation}
By the fundamental exact sequence of global class field theory,
this is a finite set. Throughout the article, we fix
$p$, $k$, $V$, $D$, and $\Ram(D)$ as above.
\section{Severi--Brauer varieties over arbitrary field}\label{arbitrary field}
In this section, we study finite subgroups of the automorphism group of a non-trivial Severi--Brauer variety of odd prime degree over an arbitrary field of characteristic different from $p$. We establish several necessary and sufficient conditions for the existence and structure of such subgroups. We also relate them to the arithmetic properties of the corresponding central simple algebra. These results will be used in the next section, where we focus on Severi--Brauer varieties over global fields and obtain a more precise characterisation.

\begin{theorem}[Skolem--Noether]\label{Skolem--Noether}
    Let $V$ be a Severi--Brauer variety over a field $F$, and let $A$ be the corresponding central simple $F$-algebra. Then
    $\Aut(V) \simeq A^*/F^*$.
\end{theorem}

Recall the definition of cyclic algebras, which generalise quaternion algebra to arbitrary degree. They are simplest example of central simple algebras.

\begin{definition}\cite[Prop.2.5.2]{GS}
    Let $F$ be any field and $L/F$ be a cyclic Galois extension. For $b \in F^*$ and a generator $\chi$ of $\Gal(L/F)$, we can associate a central simple $F$-algebra denoted by $(\chi, b)$, generated as an $F$-algebra by $L$ and an element $y$ such that 
    $$y^p=b \text{ and } \lambda y= y \chi(\lambda)
    $$
    for all $\lambda \in L$. Such algebras are called cyclic algebras.
\end{definition}

The following result gives a criterion for determining whether a central simple algebra is cyclic. It is very  useful in practice, as it characterises cyclic algebras in terms of their splitting fields.

\begin{proposition}\cite[Prop.1.5.22]{Poo}\label{characterisation of cyclic algebra}
    Let $A$ be a central simple $F$-algebra of degree $m$, and $L/F$ be an cyclic extension of degree $m$. Then $A$ is split by $L$ if and only if $A$ is a cyclic algebra isomorphic to $(\chi, b)$ where $\chi$ is a generator of $\Gal(L/F)$ and for some $b \in F^*$.
\end{proposition}

We first characterise the existence of $p$-subgroups in $D^*/F^*$ in terms of the cyclicity of $D$ and the presence of $p$-th roots of unity in $F$. This is the content of the following lemma.

\begin{lemma}\label{zmodp whole square inside}
Let $D$ be a central division algebra of prime degree $p$ over a field $F$ of characteristic different from $p$. Then we have the following.
\begin{enumerate}
    \item $D$ is a cyclic algebra if and only if $\Z/p\Z$ embeds into $D^*/F^*$.

    \item $D$ is a cyclic algebra and $\zeta_p\in F$ if and only if $(\Z/p\Z)^2$ embeds into $D^*/F^*$.
\end{enumerate}
\end{lemma}

\begin{proof}
By Albert's cyclicity criterion \cite[Chapter XI,\S 4]{Alb}, we have (1).

(2) Suppose $D$ is a cyclic algebra of degree $p$ and $\zeta_p \in F$. Then $D$  has a nicer presentation $D=(a, b)_F$, generated as $F$-algebra by $x, y \in D^*$ such that 
$$
x^p=a \in F^*, y^p=b \in F^* \text{ and } xy = \zeta_p yx.
$$
Consider the images $\Bar{x}, \Bar{y} \in D^*/F^*$. Then they have order $p$ and $\bar{x}\bar{y}=\bar{y}\bar{x}$. As $\{x^iy^j: 0 \le i, j < p\}$ forms an $F$-basis of $D$, we have $x^iy^j \not \in F^*$ for all $(i, j) \neq (0, 0)$. Thus the subgroup $\ab{\bar{x}, \bar{y}} \subset D^*/F^*$ is isomorphic to $(\Z/p\Z)^2$.

Conversely, suppose that $(\Z/p\Z)^2 \inj D^*/F^*$. Then $\Z/p\Z \inj D^*/F^*$ and hence (1) implies that $D$ is a cyclic algebra. It remains to prove that $\zeta_p \in F$. Let $x, y \in D^*$ be such that $\bar{x}, \bar{y} \in D^*/F^*$ generate a subgroup isomorphic to $(\Z/p\Z)^2$. As $\bar{x}$ and $\bar{y}$ commute, we have $xy = c yx$ for some $c \in F^*$. We claim that, $c$ is a primitive $p$-th root of unity. Since, $\bar{x}$ and $\bar{y}$ have order $p$ we have $x^p, y^p\in F^*$. So, they commute with all elements of $D^*$. Now,
$$
c^py^p=(cy)^p=(xyx^{-1})^p=xy^px^{-1}=y^p.
$$
As cancellation holds in division algebra, we have  $c^p=1$.

Suppose for a contradiction, let $c=1$. Then $x$ and $y$ commute. Since, $x^p \in F^*$ but $x \not \in F^*$, the field extension $F(x)/F$ has degree $p$, and hence $F(x)$ is a maximal subfield of $D$. Therefore, centralizer of $F(x)$ in $D$ is $F(x)$. As $y$ commutes with $x$, we have $y \in F(x)$. We now show that this contradicts the assumption that
$\bar{x}$ and $\bar{y}$ are independent. Let $\overline{F}$ be an algebraic closure of $F$, and let $\zeta_p$ be a primitive $p$-th root of unity in $\overline{F}$. Since $y\in F(x)$, we can write
$$
y=f(x),\quad
f(T)=\sum_{i=0}^{p-1}a_iT^i\in F[T].
$$
The map $\sigma$ sending $x\mapsto\zeta_p x$ defines an
$F$-embedding $F(x)\inj\overline{F}$. Since, $y \in F(x)$, we have
\begin{equation*}
\sigma(y)=\sigma(f(x))=f(\sigma(x))=\sum_{i=0}^{p-1} a_i \zeta_p^ix^i.   
\end{equation*}
Now as $y^p\in F^*$, $\sigma(y)^p=\sigma(y^p)=y^p$. So there exists an integer
$0\leq j<p$ such that 
$$
\sigma(y)= \zeta_p^j y= \zeta_p^j \sum_{i=0}^{p-1} a_i x^i.
$$
Comparing the coefficients in the basis
$1,x,\ldots,x^{p-1}$ over $F(\zeta_p)$, we obtain
$$
a_i(\zeta_p^i-\zeta_p^j)=0
\quad\text{for all }0\leq i<p.
$$
Consequently, $a_i=0$ for all $i\neq j$. Thus
$f(T)=a_jT^j$, and hence $y=a_jx^j$ with $a_j\in F^*$.
This implies that $\bar{y}=\bar{x}^j$, contradicting the independence of $\bar{x}$ and $\bar{y}$.

Therefore $c\neq1$. Since $c^p=1$ and $p$ is prime, $c$ is a primitive $p$-th root of unity. In particular, $\zeta_p\in F$. This completes the proof.
\end{proof}


For a natural number $m\geq 2$ coprime to $p$, the group $\Z/m\Z$ may also occur as a subgroup of $\Aut(V)$, where $m$ is not necessarily square-free. Indeed, such subgroups can arise from roots of unity contained in suitable degree $p$ extensions of $F$ that split the corresponding division algebra. The following lemma gives a precise criterion for the existence of cyclic subgroups of prime-to-$p$ order. Its proof uses the reduced norm.

\begin{lemma}\label{zmodm inside}
Let $V$ be a non-trivial Severi--Brauer variety of odd prime degree $p$ over an arbitrary field $F$ of characteristic different from $p$. Let $m \ge 2$ be an integer coprime to $p$. Then $\Z/m\Z$ isomorphic to a subgroup of  $\Aut(V)$ if and only if 
$F(\zeta_m) \in \sL_{F, p} \text{ and } V(F(\zeta_m)) \neq \emptyset.
$
\end{lemma}

\begin{proof}
Let $D$ be the central division algebra corresponding to $V$. Suppose that $\Z/m\Z$ embeds into $\Aut(V)\simeq D^*/F^*$.
Let $x\in D^*$ be such that $\bar{x}\in D^*/F^*$ has order $m$. This implies that $x^m=a\in F^*$. Taking reduced norms, we obtain
$$
N_{D/F}(x)^m=N_{D/F}(x^m)=a^p.
$$
Since $(m,p)=1$, there exist integers $u,v$ such that
$mu+pv=1$. Therefore,
$$
x^m= a = a^{mu+pv}= (a^u)^m(a^p)^v = (a^u N_{D/F}(x)^v)^m.
$$
Letting $\lambda=a^uN_{D/F}(x)^v\in F^*$, we get $(x/\lambda)^m=1.$ Since the image of $x$ in $D^*/F^*$ has order
$m$, the element $x/\lambda$ itself has order exactly
$m$. Thus we have $x=\lambda\zeta_m^i $ for some integer $i$ coprime to $m$. In particular,
$F(x)=F(\zeta_m)$. Since $x\notin F$ and $D$ has prime degree $p$, we have $[F(\zeta_m):F]=p$. As the image of $\zeta_m$ in $D^*/F^*$
has order $m$, we must have $\zeta_q\notin F$ for every prime $q\mid m$. That is $F(\zeta_m) \in \sL_{F, p}$. Now, by \cite[Prop.1.5.6]{Poo}
$F(\zeta_m)$ is a maximal subfield of $D$, and hence
$V(F(\zeta_m))\neq\emptyset$.

Conversely, suppose that $F(\zeta_m)\in \sL_{F,p}$ with $V(F(\zeta_m))\neq\emptyset$. Since $F(\zeta_m)$ has degree $p$ over $F$ and splits $D$, Proposition~\ref{characterisation of cyclic algebra}
implies that $D$ is a cyclic algebra. In particular, $F(\zeta_m)$ is a maximal subfield of $D$. The element $\zeta_m\in D^*$ has order $m$. Moreover, the condition $\zeta_q\notin F$ for every prime $q\mid m$ ensures that $\zeta_m^d \not \in F^*$ for all proper divisor $d$ of $m$. Hence, the image of $\zeta_m$ in $D^*/F^*$ has order exactly $m$. This completes the proof.
\end{proof}

\begin{lemma}\label{G is in zmodpsquare}
Let $V$ be a non-trivial Severi--Brauer variety of odd prime degree $p$ over an arbitrary field $F$ of characteristic different from $p$. Assume that
$\zeta_p\notin F$ and $V(L)=\emptyset$ for all $L\in\sL_{F,p}$. Let $G$ be a non-trivial finite subgroup of $\Aut(V)$. Then $G$ is isomorphic to a subgroup of $(\Z/p\Z)^2$.
\end{lemma}

\begin{proof}
By \cite[Theorem 1.4]{Sav}, there exists a positive integer $n$ such that every prime divisor $q$ of $n$ satisfies $q\equiv 1\pmod p$, and
$$
G\subseteq
(\Z/n\Z\rtimes\Z/p\Z)\times\Z/p\Z.
$$
In particular, $(n,p)=1$. By Lemma~\ref{zmodm inside},
$\Aut(V)$ contains no element of order prime to $p$.
Hence, by Cauchy's theorem, $G$ is a $p$-group. Since $(n,p)=1$, a Sylow $p$-subgroup of 
$(\Z/n\Z\rtimes\Z/p\Z)\times\Z/p\Z$
is isomorphic to $(\Z/p\Z)^2$. Hence, $G$ is isomorphic to a subgroup of $(\Z/p\Z)^2$.
\end{proof}

\section{Severi--Brauer varieties over global fields}\label{Severi--Brauer varieties over global fields}

In this section, we study finite subgroups of the automorphism group of a non-trivial Severi--Brauer variety of odd prime degree over a global field of characteristic different from $p$. In Proposition~\ref{subgroup of Aut}, we obtain a characterisation of the cyclic subgroups that can be embedded into the automorphism group. We then use this characterisation to prove our main theorem, which gives necessary and sufficient
conditions for every non-trivial finite subgroup of the automorphism group to be isomorphic to $\Z/p\Z$. We also establish a finiteness result for cyclic degree-$p$ cyclotomic extensions of global fields and deduce a corollary for number fields linearly disjoint from
$\Q^{\mathrm{ab}}$ over $\Q$.

\begin{proposition}\label{subgroup of Aut}
Let $V$ be a non-trivial Severi--Brauer variety of odd prime degree $p$ over a global field $k$ of characteristic different from $p$. Then the following hold.
\begin{enumerate}
    \item The corresponding central simple algebra $D$ is a cyclic algebra, and $\Z/p\Z$ embeds into $\Aut(V)$.
    \item The group $(\Z/p\Z)^2$ embeds into $\Aut(V)$ if and only if $\zeta_p \in k$.
    \item Let $m\geq 2$ be an integer coprime to $p$. Then $\mathbb{Z}/m\mathbb{Z}$ embeds into $\Aut(V)$ if and only if $k(\zeta_m)\in\sL_{k,p}$ and $V(k(\zeta_m))\neq\emptyset$.
\end{enumerate}
\end{proposition}

\begin{proof}
Let $D$ be the central simple algebra corresponding to $V$. By Wedderburn's theorem, $D$ must be a division algebra. By \cite{BNH} (see also \cite[Thm.~32.20]{Ren}), $D$ is a cyclic algebra. This proves (1) and (2) by Lemma~\ref{zmodp whole square inside} together with the Skolem--Noether theorem (Theorem~\ref{Skolem--Noether}).

(3) The embedding criterion follows directly from Lemma~\ref{zmodm inside}. We now give an equivalent description of the condition
$V(k(\zeta_m)) \neq \emptyset$ in terms of the ramification locus of $D$. Since, $k$ is a global field, $V(k(\zeta_m)) \neq \emptyset$ if and only if
$k(\zeta_m)$ splits $D$. By the Albert--Brauer--Hasse--Noether theorem, this is equivalent to saying that $k(\zeta_m)_w$ splits $D_v$ for every
$v \in \Ram(D)$ and every place $w$ of $k(\zeta_m)$ lying above $v$. By \cite[Thm.~1.5.34]{Poo}, we have
\[
\inv_w(D_v \otimes_{k_v} k(\zeta_m)_w)
=
[k(\zeta_m)_w:k_v]\inv_v(D_v).
\]
Since $D_v$ is a division algebra over the local field
$k_v$, we have
\[
\per(D_v)=\ind(D_v)=\deg(D_v)=p.
\]
Consequently, $k(\zeta_m)_w$ splits $D_v$ if and only if
$p \mid [k(\zeta_m)_w:k_v].
$
Since $[k(\zeta_m):k]=p$, this is equivalent to
$
[k(\zeta_m)_w:k_v]=p,
$
which holds if and only if $v$ does not split in
$k(\zeta_m)/k$.

Thus, $V(k(\zeta_m)) \neq \emptyset$ if and only if no place $v \in \Ram(D)$ splits in $k(\zeta_m)/k$.
\end{proof}

\begin{lemma}\label{Cyclic degree $p$ cyclotomic extension}
Let $k$ be a global field. Then there are only finitely many cyclic degree $p$ cyclotomic extensions of $k$.
\end{lemma}

\begin{proof}
Suppose first that $k$ is a number field. If
$[k(\zeta_m):k]=p$ for some integer $m\ge 2$, then
$$
\varphi(m)=[\Q(\zeta_m):\Q]
\leq [k(\zeta_m):\Q]
=p[k:\Q].
$$
Since $\varphi(m)\to\infty$ as $m\to\infty$, there are only finitely many such integers $m$.

Now suppose that $k$ is a global function field of characteristic $\ell>0$, with constant field $\F_q$.
We may assume that $m$ is coprime to $\ell$. Since
$\zeta_m$ is an algebraic element over $\F_q$, we have
$$
[k(\zeta_m):k]=[\F_q(\zeta_m):\F_q].
$$
If $[k(\zeta_m):k]=p$, then
$
\F_q(\zeta_m)=\F_{q^p}.
$
Consequently, $m\mid q^p-1$, and hence there are only finitely many such integers $m$.

Hence, in either case, there are only finitely many cyclic degree $p$ cyclotomic extensions of $k$.
\end{proof}

\begin{corollary}\label{no non-trivial element of order prime to p}
Let $p$, $k$, and $V$ be as in Proposition~\ref{subgroup of Aut}.
Then $\Aut(V)$ contains no non-trivial element of order coprime to $p$ if and only if $V(L)=\emptyset$ for every
$L\in\sL_{k,p}$.
\end{corollary}

\begin{proof}
For any group $G$, containing an element of order $m$ is equivalent to an embedding of $\Z/m\Z$ into $G$. Then by definition,
\begin{equation*}
\sL_{k, p}=\{k(\zeta_m)/k: [k(\zeta_m):k]=p \text{ and } \zeta_q \not \in k \text{ for all prime } q\mid m\}
\end{equation*}

By Proposition~\ref{subgroup of Aut}(3), for every
$L=k(\zeta_m)\in\sL_{k,p}$, we have
$$
\Z/m\Z\inj \Aut(V)
\quad \Longleftrightarrow \quad
V(L)\neq\emptyset.
$$
Hence, the corollary follows.
\end{proof}

Now we are in a position to prove the main theorem of the paper.

\begin{proof}[Proof of Theorem~\ref{main theorem}]
Let $V$ be a non-trivial Severi--Brauer variety of odd prime
degree $p$ over a global field $k$ of characteristic different
from $p$. Let $D$ be the corresponding division algebra.

Suppose first that every non-trivial finite subgroup of
$\Aut(V)$ is isomorphic to $\Z/p\Z$.
By Proposition~\ref{subgroup of Aut}(1),
$\Z/p\Z$ embeds into $\Aut(V)$. On the other hand,
$(\Z/p\Z)^2$ cannot embed into $\Aut(V)$, since it is a
non-trivial finite subgroup not isomorphic to $\Z/p\Z$.
Thus, by Proposition~\ref{subgroup of Aut}(2),
$\zeta_p\notin k$. Moreover, $\Aut(V)$ contains no non-trivial element of
order prime to $p$. Hence, by
Corollary~\ref{no non-trivial element of order prime to p},
we have
$
V(L)=\emptyset
$
for every $L\in\sL_{k,p}$.

Conversely, suppose that $\zeta_p\notin k$ and that
$V(L)=\emptyset$ for every $L\in\sL_{k,p}$. By Corollary~\ref{no non-trivial element of order prime to p},
$\Aut(V)$ contains no non-trivial element of order prime
to $p$.

Let $G$ be any non-trivial finite subgroup of $\Aut(V)$.
By Lemma~\ref{G is in zmodpsquare}, we have
$
G\subseteq (\Z/p\Z)^2.
$
Since $\zeta_p\notin k$, Proposition~\ref{subgroup of Aut}(2) implies that $(\Z/p\Z)^2$ does not embed into $\Aut(V)$. Consequently, $G$ cannot be isomorphic to $(\Z/p\Z)^2$.
Since $G$ is non-trivial, we conclude that
$
G\simeq\Z/p\Z.
$
This completes the proof.
\end{proof}

\begin{proof}[Proof of Corollary~\ref{main corollary}]
Suppose that $\zeta_p\notin k$ and that $k$ has no
cyclic degree-$p$ cyclotomic extension. Then
$\sL_{k,p}=\emptyset$. Hence, the sufficient condition of
Theorem~\ref{main theorem} is automatically satisfied, and
the first part of result follows.

Now suppose that $k$ is linearly disjoint from
$\Q^{\mathrm{ab}}$ over $\Q$. Then
$
k\cap \Q^{\mathrm{ab}}=\Q.
$
By Kronecker--Weber theorem, $\zeta_p \not \in k$. Suppose, for a contradiction, that
$[k(\zeta_m):k]=p$ for some integer $m\ge 2$.
Since $k$ is linearly disjoint from $\Q^{\mathrm{ab}}$ over
$\Q$, it is linearly disjoint from $\Q(\zeta_m)$ over $\Q$.
Therefore,
\[
p=[k(\zeta_m):k]
=[\Q(\zeta_m):\Q]
=\varphi(m).
\]
This is impossible, since $p$ is odd and
$\varphi(m)$ is even for every $m\ge 3$. Thus, $k$ has no cyclic degree $p$ cyclotomic extension.
The result follows from the first part.
\end{proof}

The following example shows that, for a fixed global field $k$ with $\zeta_p \notin k$, the conclusion of Theorem~\ref{main theorem} need not hold uniformly for all non-trivial Severi--Brauer varieties of degree $p$ over $k$.

\begin{example}\label{may not be uniform}
Let $p$ be an odd prime. Choose a second prime $q \equiv 1 \pmod{p}$. Since $\Gal(\Q(\zeta_q)/\Q) \cong (\Z/q\Z)^*$ is cyclic of order $q-1$ and $p \mid (q-1)$, there is a unique subfield $k \subset \Q(\zeta_q)$ such that $[\Q(\zeta_q):k]=p$. Since $k \subset \Q(\zeta_q)$, the only prime ramified in $k/\Q$ is $q$, whereas $p$ ramifies in $\Q(\zeta_p)/\Q$ and $q \neq p$. Therefore $\zeta_p \notin k$. Letting $L := \Q(\zeta_q) = k(\zeta_q)$, we have $[L:k]=p$ and $\zeta_q \notin k$, so $L \in \sL_{k,p}$.

 By Lemma~\ref{Cyclic degree $p$ cyclotomic extension}, the set $\sL_{k,p}$ is finite. Let $M$ be the compositum of all extensions in $\sL_{k,p}$. Since $M/k$ is a finite Galois extension, by the Chebotarev density theorem there exist two distinct finite places $v_1, v_2$ of $k$ that split completely in $M/k$. Therefore they split completely in every $L' \in \sL_{k,p}$. By the exact sequence of global class field theory (see Definition~\ref{exact seq of global CFT}), there exists a central division algebra $D_1$ of degree $p$ over $k$ with local invariants $\inv_{v_1}(D_1) = 1/p$, $\inv_{v_2}(D_1) = -1/p$ in $\Q/\Z$, and $\inv_v(D_1) = 0$ for all $v \notin \{v_1,v_2\}$. Let $V_1$ be the corresponding non-trivial Severi--Brauer variety of degree $p$ over $k$. Since $v_1 \in \Ram(V_1)$ splits in every $L' \in \sL_{k,p}$, we have $V_1(L') = \emptyset$ for all $L' \in \sL_{k,p}$ (see proof of Proposition~\ref{subgroup of Aut}(3)). By Theorem~\ref{main theorem}, every non-trivial finite subgroup of $\Aut(V_1)$ is isomorphic to $\Z/p\Z$.

 By similar arguments, choose $(w_1, w_2, D_2)$, where $w_1, w_2$ are two distinct finite places of $k$ that are inert in $L/k$ and $D_2$ is a division algebra of degree $p$ over $k$ such that $\inv_{w_1}(D_2) = 1/p, \inv_{w_2}(D_2) = -1/p$, and $\inv_w(D_2) = 0$ for all $w \notin \{w_1,w_2\}$. Let $V_2$ be the corresponding non-trivial Severi--Brauer variety of degree $p$ over $k$. Because $w_1$ and $w_2$ are inert in $L/k$, we have $[L_{w_i}: k_{w_i}]=p$ for $i=1,2$. Therefore by \cite[Thm.~1.5.34]{Poo}, $D_2 \otimes_k L$ is split at every place of $L$. By the local-global principle, $D_2 \otimes_k L$ is split, i.e., $V_2(L) \neq \emptyset$. By Theorem~\ref{main theorem}, $\Aut(V_2)$ contains a non-trivial finite subgroup not isomorphic to $\Z/p\Z$.

Hence, over the same global field $k$, the conclusion of Theorem~\ref{main theorem} holds for $V_1$ but fails for $V_2$.
\end{example}

\noindent \textbf{Acknowledgements.}  The author acknowledges the support provided by the Institute Postdoctoral fellowship at IISER Mohali.\\

\noindent \textbf{AI Declaration.} The author acknowledges the use of a free version of Gemini to brainstorm and verify mathematical ideas and review the literature. The author independently developed the mathematical content, structured the paper, and wrote the manuscript in his own words. All mathematical details have been independently verified by the author, who takes full responsibility for the paper.

\bibliographystyle{plain}

\begin{thebibliography}{99}

\bibitem[Alb61]{Alb} A. A. Albert, Structure of algebras, American Mathematical Society Colloquium Publications, Revised printing,
American Mathematical Society, Providence, RI, 1961.

\bibitem[BNH32]{BNH} R. Brauer, E. Noether and H. Hasse, 
Beweis eines Hauptsatzes in der Theorie der Algebren, J. Reine Angew. Math. {\bf 167} (1932), 399–404.

\bibitem[GS17]{GS} P. Gille and T. Szamuely, Central Simple Algebras and Galois Cohomology, Cambridge
Studies in Advanced Mathematics, Vol. 165, 2nd edn. (Cambridge University Press, Cambridge, 2017).

\bibitem[Poo17]{Poo} B. Poonen, Rational Points on Varieties, Graduate Studies in Mathematics, Vol. {\bf 186} (American Mathematical Society, Providence, RI, 2017).

\bibitem[Ren75]{Ren} I. Reiner, Maximal orders, London Mathematical Society Monographs, no. 28, Oxford University Press, Oxford, 2003 (reissue of the 1975 Academic Press edition).

\bibitem[Sav25]{Sav} A. Savelyeva, Finite subgroups of automorphism groups of Severi--Brauer varieties, preprint (2025), \href{https://arxiv.org/abs/2503.20514}{arXiv:2503.20514}.

\bibitem[Shr21]{Shr} C. Shramov, Finite groups acting on Severi–Brauer surfaces, Eur. J. Math. 7, no. 2, (2021) 591--612.


\bibitem[Son26]{Son} A. Sonina, Finite subgroups of automorphism groups of Severi--Brauer varieties of prime degree, preprint (2026), \href{https://arxiv.org/abs/2508.03916}{arXiv:2508.03916}.


\bibitem[SV26]{SV} Raisa V. Serova, Anastasia V. Vikulova, Automorphism groups of Severi--Brauer varieties of odd prime degree over $\Q$, preprint (2026), \href{https://arxiv.org/abs/2611.29033v2}{arxiv:2611.29033}.

\bibitem[Vik24]{Vik} A. V. Vikulova, Birational automorphism groups of Severi–Brauer surfaces over the field of rational numbers, Int. Math. Res. Not. 2024, no. {\bf 24} (2024), 14638--14654.




\end{thebibliography}

\end{document}